\documentclass[11pt,a4paper]{article}
\usepackage{authblk}

\usepackage[T1]{fontenc}
\usepackage{lmodern,amsmath,amssymb,amsthm,microtype}
\usepackage[top=23mm,bottom=23mm,left=25mm,right=25mm]{geometry}
\usepackage[unicode,hidelinks]{hyperref}
\usepackage{enumitem}
\hypersetup{pdftitle={Doubling extensions of measures on homogeneous Cantor sets},pdfauthor={Xiaohua Wang and Fan Wen}}
\newtheorem{theorem}{Theorem}[section]
\newtheorem{mainresult}{Theorem}

\theoremstyle{definition}
\newtheorem{example}[theorem]{Example}
\theoremstyle{plain}
\newtheorem{proposition}[theorem]{Proposition}
\newtheorem{lemma}[theorem]{Lemma}
\newtheorem{corollary}[theorem]{Corollary}
\numberwithin{equation}{section}
\newcommand{\cI}{\mathcal I}
\newcommand{\cG}{\mathcal G}

\newcommand{\cD}{\mathcal D}
\newcommand{\cR}{\mathcal R}

\newcommand{\abs}[1]{\lvert #1\rvert}

\newcommand{\eps}{\varepsilon}

\allowdisplaybreaks[1]
\setlist[itemize]{nosep,leftmargin=1.4em}
\setlist[enumerate]{itemsep=2pt,topsep=3pt,leftmargin=2em}
\title{\bf\huge Doubling extensions of measures on homogeneous Cantor sets\thanks{Supported by NSFC (Nos. 12571094 and 12501112)}}

\author[1]{Xiaohua Wang}
\author[2]{Fan Wen\thanks{Corresponding author(wenfan@jnu.edu.cn)}}

\affil[1]{\small China Economics and Management Academy, Central University of Finance and Economics, Beijing, China, fridman\_wxh@163.com}
\affil[2]{\small Department of Mathematics, Jinan University, Guangzhou, China, wenfan@jnu.edu.cn}

\begin{document}
\maketitle

\vspace{-10pt}

\begin{abstract}
Let $E$ be a homogeneous Cantor set in $[0,1]$. Suppose that the branching numbers are bounded or that the gaps in each parent have equal length. We prove that the doubling measures on $E$ coincide with the restrictions of doubling measures on $[0,1]$ if and only if $E$ is fat for doubling measures on the line. With unbounded branching and unequal gaps, we construct a fat set for which the two measure classes are disjoint. For a homogeneous Cantor set with bounded branching, we give an extension criterion for a class of prescribed doubling measures in the case the set is not fat. Applying this criterion to a family of homogeneous Cantor sets with polynomially decaying deletion ratios, we compute exact extension thresholds, including one for measures with unbounded memory on a fixed ternary set.
\end{abstract}

\section{Introduction and main results}

Let $X=[0,1]$ and let $E\subset X$ be compact. For $Y=E$ or $X$, put $B_Y(x,r)=Y\cap[x-r,x+r]$. Write $\cD(Y)$ for the class of finite Borel measures $\lambda$ on $Y$ for which there is a constant $D_\lambda$ such that
\[
 0<\lambda(B_Y(x,2r))\le D_\lambda\lambda(B_Y(x,r))
 \qquad(x\in Y,\ r>0).
\]
There is a second class of measures on $E$, obtained by restriction:
\[
 \cR(E)=\{\,\nu|_E:\nu\in\cD(X)\,\}.
\]
This definition includes the zero measure whenever some $\nu\in\cD(X)$ gives $E$ mass zero. For $\mu\in\cD(E)$, membership in $\cR(E)$ means that some $\nu\in\cD(X)$ agrees with $\mu$ on every Borel subset of $E$.

We study the extension problem first for a set and then for a prescribed measure. For which homogeneous Cantor sets does $\cD(E)\subseteq\cR(E)$ hold, and when do the two classes coincide? For a fixed $E$, how can one decide whether a given $\mu\in\cD(E)$ belongs to $\cR(E)$? The first question is related to \emph{fatness}: every locally finite, full-support doubling measure on $\mathbb R$ gives a fat set positive mass. Fatness concerns the single number $\nu(E)$. Extension prescribes the masses of all Borel subsets of $E$. A gap illustrates the additional constraint. Any doubling extension must put mass inside the gap in proportion to the mass already present near its endpoints. The resulting lower bounds must be summable over all gaps.

\subsection{The interval construction}
Put $\cI_0=\{X\}$. Fix integers $m_n\ge2$ and numbers $0<c_n<1/m_n$. At stage $n$, remove $m_n-1$ disjoint open gaps from the interior of each $I\in\cI_{n-1}$ so that the remaining $m_n$ closed intervals each have length $c_n|I|$. Order these children from left to right. Write $\cI_n$ for the level-$n$ children, $\cG_n(I)$ for the gaps removed from $I$, and
\[
 E=\bigcap_{n\ge0}\bigcup_{I\in\cI_n} I,\qquad
 \ell_0=1,\qquad \ell_n=\prod_{j=1}^n c_j,\qquad \alpha_n=1-m_nc_n .
\]
We call $E$ a \emph{homogeneous Cantor set}. Since only interior gaps are removed, the first and last children contain the endpoints of their parent, and every basic interval has both endpoints in $E$. In each $I\in\cI_{n-1}$ the gaps have total length $R_n=\alpha_n\ell_{n-1}$. Their individual lengths may differ within $I$ and between parents at the same level.

Requiring all gaps in each parent to have equal length gives the \emph{uniform Cantor set} of Wei, Wen and Wen \cite[Section~1]{WWW15}. Their parameter for the length of one gap relative to its parent is $\alpha_n/(m_n-1)$ in our notation. Write $M=\sup_n m_n$, allowing $M=\infty$. Each result below specifies the branching assumption it needs.

For a measure $\mu$ on $E$ we write $\mu(I)=\mu(E\cap I)$ for an interval $I$. The notation $A\lesssim B$ means $A\le C B$ with $C$ independent of the levels, intervals and radii under consideration. We write $A\asymp B$ if both inequalities hold.

\subsection{Universal extension and restriction}

\begin{mainresult}[Universal extension and restriction]\label{thm:universal}
Suppose that $M=\sup_n m_n<\infty$, or that all gaps in each parent have equal length. The following four conditions are equivalent.
\begin{enumerate}[label=\textup{(\roman*)}]
\item\label{item:all} $\cD(E)\subseteq\cR(E)$.
\item\label{item:fat} $E$ is fat for doubling measures on $\mathbb R$.
\item\label{item:powers} $\displaystyle\sum_{n=1}^{\infty}\alpha_n^s<\infty$ for every $s>0$.
\item\label{item:restrict} $\cR(E)\subseteq\cD(E)$.
\end{enumerate}
When these conditions hold, each $\mu\in\cD(E)$ has an extension $\nu\in\cD(X)$ such that
\begin{equation}\label{eq:trace}
 \nu(B_X(x,r))\asymp\mu(B_E(x,r))\qquad(x\in E,\ r>0).
\end{equation}
\end{mainresult}

Thus $\cD(E)=\cR(E)$ exactly when $E$ is fat, in either of the two geometric settings. In particular, the equivalence holds for uniform Cantor sets with unbounded branching. In the proof of \ref{item:restrict} we obtain \eqref{eq:trace} for every $\nu\in\cD(X)$ with $\mu=\nu|_E$ whenever \ref{item:powers} holds. Ojala~\cite{Ojala,Thesis} studies restriction questions for regular constructions. For uniform Cantor sets the equivalence of \ref{item:fat} and \ref{item:powers} is due to Han, Wang and Wen~\cite{HWW}. Related fatness criteria for Moran constructions are given in \cite{LZY,LWX}.

The equal-gap hypothesis matters when the branching numbers are unbounded. In that setting fatness alone can coexist with complete failure of extension.

\begin{example}[A fat set with disjoint measure classes]\label{thm:unbounded}
There exists a fat homogeneous Cantor set $E\subset[0,1]$ with unbounded branching and unequal gaps such that $\cD(E)\cap\cR(E)=\varnothing$.
\end{example}

\subsection{Extension of a prescribed measure}

Wang and Wen~\cite{WW} studied binomial measures on middle-interval Cantor sets, and Sun and Wang~\cite{SW} examined intrinsic doubling of binomial measures on generalized ternary Cantor sets. For uniform Cantor sets, Wei, Wen and Wen~\cite[Theorem~3]{WWW15} obtained an extension criterion for measures defined by eventually uniform probability vectors. Wang, Wen and Wen~\cite{WWW08} studied doubling measures on Whitney modification sets. Under suitable geometric assumptions, Cs\"ornyei and Suomala~\cite[Lemma~5.2]{CS} described ambient doubling measures using measures on the Cantor set augmented by the midpoints of its gaps. That description includes the masses assigned to the isolated midpoints. We seek a test using only the measure originally prescribed on $E$.

Assume $2\le m_n\le M<\infty$. Fix $\mu\in\cD(E)$ and normalize $\mu(E)=1$. Write $I_{i_1\cdots i_j}$ for the basic interval obtained by choosing the $i_k$th child at level $k$, and let $I_\varnothing=X$. If $u=i_1\cdots i_{j-1}$ is the address of a parent, the fraction of its mass carried by child $i$ is
\[
 q_j(i\mid u)=\frac{\mu(I_{ui})}{\mu(I_u)}
 \qquad (1\le i\le m_j).
\]
For instance, in a ternary construction $I_{13}$ is the third child of $I_1$, and $I_{132}$ is the second child of $I_{13}$. Thus $q_3(2\mid13)=\mu(I_{132})/\mu(I_{13})$. Conversely, prescribing these ratios specifies the measure by successive subdivision.

We impose two conditions on the child-to-parent ratios. First, there is a single $\eps>0$ such that
\begin{equation}\label{eq:positive}
 q_j(i\mid u)\ge\eps
 \qquad\text{for every level, parent and child}.
\end{equation}
Second, we control how much a ratio can change when two parent addresses agree on their most recent choices. For $l\ge0$, let $v_l$ be the supremum of
\[
 \big|\log q_j(i\mid u)-\log q_j(i\mid u')\big|
\]
over $j>l$, $1\le i\le m_j$, and all pairs of words $u,u'$ of length $j-1$ with the same last $l$ symbols. For $l=0$ every pair of words at the same level is allowed. The logarithmic variations are summable if $V=\sum_{l\ge0}v_l<\infty$.

Put $F(r)=\mu(E\cap[0,r])$ for $0<r\le1$. At stage $n$ the interval $[0,\ell_{n-1}]$ is the leftmost parent, and $R_n=\alpha_n\ell_{n-1}$ is the total length of the gaps removed from it. Thus $F(R_n)/F(\ell_{n-1})$ is the fraction of that parent's mass lying within $R_n$ of $0$.

\begin{mainresult}[A one-endpoint criterion]\label{thm:variation}
Suppose $2\le m_n\le M<\infty$. Let $\mu\in\cD(E)$ have child-to-parent mass ratios satisfying \eqref{eq:positive} and $V<\infty$. Then $\mu\in\cR(E)$ if and only if
\begin{equation}\label{eq:series}
 \sum_{n=1}^{\infty}\frac{F(\alpha_n\ell_{n-1})}{F(\ell_{n-1})}<\infty .
\end{equation}
When the series converges, one can choose an extension satisfying \eqref{eq:trace}.
\end{mainresult}

The test samples $\mu$ only at the left endpoint of $X$. The variation bound relates this mass to endpoint masses in other parents, and intrinsic doubling compares the two sides of a largest gap. Together these comparisons control the mass required by all the gaps.

For a measure with finite memory, the test also has an explicit product form. Fix an integer $h\ge1$ and suppose that at level $j$ the ratios depend only on the last $\min(h,j-1)$ symbols of the parent word. Write $e_j^-=1$ and $e_j^+=m_j$ for the extreme symbols. For $j>h$, denote by $q_j(i\mid v)$ the common value on words ending in a given suffix $v$ of length $h$, and set
\[
 b_j^s=q_j(e_j^s\mid e_{j-h}^s,\ldots,e_{j-1}^s)
 \qquad (s\in\{-,+\}).
\]
Each level-$(n-1)$ parent has a gap of length at least $R_n/(M-1)$. Take the first depth for which a cylinder fits inside half that length bound, and put
\begin{align}
 k_n&=\min\{k\ge1:\ \ell_{n-1+k}\le R_n/[2(M-1)]\},\label{eq:depth}\\
 P_n^s&=\prod_{j=n+h+1}^{n+k_n-1}b_j^s,\qquad T_n=P_n^-+P_n^+ .\label{eq:products}
\end{align}
An empty product equals one.

\begin{corollary}[Finite memory]\label{cor:finite}
Suppose $2\le m_n\le M<\infty$ and $\mu\in\cD(E)$ has memory $h$ and satisfies \eqref{eq:positive}. Then $\mu$ has a doubling extension to $X$ if and only if $\sum_{n\ge1}T_n<\infty$. In this case there is an extension satisfying \eqref{eq:trace}.
\end{corollary}

Section~\ref{sec:packing} constructs an extension from estimates on the complementary intervals. Section~\ref{sec:markov} proves Theorem~\ref{thm:variation} and gives a sufficient condition for intrinsic doubling. We use both results in Section~\ref{sec:global} to prove Theorem~\ref{thm:universal} and construct Example~\ref{thm:unbounded}. In Section~\ref{sec:critical} the underlying set is held fixed. Example~\ref{ex:run} gives a family with unbounded memory in which some measures extend and others do not. Corollary~\ref{cor:critical} shows that the local dimensions at all gap endpoints may agree for two measures with different extension behavior.

\section{The mass of a gap and a criterion for extension}\label{sec:packing}

\subsection{The mass required by one gap}

Take one gap $(a,b)$ of a closed set $E\subset X=[0,1]$ containing $0$ and $1$. A measure $\mu$ on $E$ prescribes the masses of the balls centered at $a$ and $b$ but leaves the mass of $(a,b)$ to be chosen. If the extension is to be doubling, the gap must receive enough mass to compare a ball at its midpoint with a ball reaching either endpoint.

\begin{lemma}[A necessary estimate at a gap]\label{lem:necessary}
Let $\mu$ be a finite Borel measure on $E$ and suppose that $\nu\in\cD(X)$ extends $\mu$. For a gap $G=(a,b)$ of length $g=b-a$ one has
\[
 \mu(B_E(a,g))+\mu(B_E(b,g))\le 2D_\nu^3\,\nu(G).
\]
The sum of the left-hand sides over all gaps is finite.
\end{lemma}
\begin{proof}
Let $y=(a+b)/2$. The ball $B_X(y,g/4)$ lies inside the gap, and $B_X(y,2g)$ contains both endpoint balls. The radii differ by a factor of eight, so each endpoint ball has $\mu$-mass at most $D_\nu^3\nu(G)$. Summing over the disjoint gaps gives the last assertion.
\end{proof}

We will also use the standard power estimate for nested intervals \cite[Lemma~1]{LWX}. For each $\nu\in\cD(X)$ there are constants $C<\infty$ and $q>0$ such that
\begin{equation}\label{eq:ambientpower}
 \nu(J)\le C\left(\frac{|J|}{|I|}\right)^q\nu(I)
 \qquad(J\subset I\subset X,\quad |J|>0).
\end{equation}
The same estimate holds for bounded intervals on the line when $\nu$ is a locally finite doubling measure on $\mathbb R$.

\subsection{Filling the gaps}

For the construction we ask that balls centered on $E$ retain comparable mass after the gaps have been filled, as in \eqref{eq:trace}. For any finite Borel measure $\mu$ on $E$, write $F_z(t)=\mu(B_E(z,t))$ for the mass seen at $z$ at radius $t$, and write
\[
 w_\mu(G)=F_a(g)+F_b(g),\qquad G=(a,b),\quad g=b-a,
\]
for the endpoint mass required by Lemma~\ref{lem:necessary}. When $\mu$ is doubling on $E$, either endpoint suffices to estimate $w_\mu(G)$ up to a constant, since $B_E(a,g)\subset B_E(b,2g)$ and the reverse inclusion holds on interchanging $a$ and $b$. Below, $\cG$ denotes the family of all gaps of $E$.

\begin{theorem}[A ball criterion for extension]\label{thm:pack}
Let $\mu\in\cD(E)$. A doubling extension satisfying \eqref{eq:trace} exists if and only if both of the following conditions hold.

\smallskip
\noindent\textit{Decay at one center.} There are $A<\infty$ and $\gamma>0$ such that
\begin{equation}\label{eq:decay}
 F_x(t)\le A(t/R)^\gamma F_x(R)
 \qquad(x\in E,\quad 0<t\le R\le1).
\end{equation}
\noindent\textit{Sum over gaps in one ball.} There is $K<\infty$ such that
\begin{equation}\label{eq:ballpacking}
 \sum_{\substack{G\in\cG\\G\subset B_X(x,r)}}w_\mu(G)\le K F_x(r)
 \qquad(x\in E,\quad 0<r\le1).
\end{equation}
The extension can be chosen absolutely continuous on each gap.
\end{theorem}
\begin{proof}
\emph{Necessity.}
Let $\nu$ be an extension satisfying \eqref{eq:trace}. For $0<t\le R\le1$ the length ratio of $B_X(x,t)$ to $B_X(x,R)$ is at most $2t/R$, including when either interval meets the boundary of $X$. The ambient estimate \eqref{eq:ambientpower} and the comparison \eqref{eq:trace} give \eqref{eq:decay}. Summing Lemma~\ref{lem:necessary} over gaps contained in $B_X(x,r)$ bounds the left-hand side of \eqref{eq:ballpacking} by $2D_\nu^3\nu(B_X(x,r))\lesssim F_x(r)$.

\emph{Mass inside a gap.}
Assume \eqref{eq:decay} and \eqref{eq:ballpacking}. In the half of $G=(a,b)$ adjoining $a$, we want the mass up to depth $t$ to be comparable to $F_a(t)$. On the two halves put $\mathrm d\sigma_G(y)=H_G(y)\,\mathrm dy$, where
\begin{equation}\label{eq:density}
 H_G(y)=
 \begin{cases}
 F_a(y-a)/(y-a),&a<y\le(a+b)/2,\\
 F_b(b-y)/(b-y),&(a+b)/2<y<b .
 \end{cases}
\end{equation}
For either endpoint $z$ and $0<t\le g/2$, the mass of the segment adjoining $z$ satisfies
\begin{equation}\label{eq:integral}
 \int_0^t F_z(s)\,\frac{\mathrm ds}{s}\asymp F_z(t).
\end{equation}
Indeed, \eqref{eq:decay} bounds the integral by $A F_z(t)/\gamma$. Integrating just over $[t/2,t]$ gives a lower bound of $(\log 2)F_z(t/2)\gtrsim F_z(t)$. Adding the two half-gap masses gives $\sigma_G(G)\asymp w_\mu(G)$. For $g/2<t\le g$, the entire gap has mass at most $C F_z(t)$ by endpoint comparability and doubling. Thus the same upper bound applies to a segment adjoining $z$ at every depth $t\le g$.

Set $\nu=\mu+\sum_{G\in\cG}\sigma_G$. Taking $r=1$ in \eqref{eq:ballpacking} shows that $\nu$ is finite. It agrees with $\mu$ on $E$ and has full support on $X$.

\emph{Balls centered on $E$.}
Fix $B=B_X(x,r)$ with $x\in E$ and $0<r\le1$. The gaps entirely contained in $B$ contribute at most $C K F_x(r)$. At most two further gaps meet $B$ in positive length, since each must cross one end of the interval $B$. For such a gap, the intersection with $B$ starts at an endpoint $z\in B$ and has length at most $\min\{g,2r\}$. Its mass is at most $C F_z(\min\{g,2r\})\le C F_x(3r)$. Doubling of $\mu$ now gives $\nu(B)\lesssim F_x(r)$, while $\nu|_E=\mu$ supplies the reverse inequality. For $r\ge1$, $B_X(x,r)=X$, so the case $r=1$ suffices. This proves \eqref{eq:trace} and the doubling inequality for centers on $E$.

\emph{Balls centered inside a gap.}
Let $x\in G$, take a nearest endpoint $z$, and put $d=|x-z|$. If $r\le d/4$, all points of $B_X(x,2r)$ have distance between $d/2$ and $3d/2$ from their nearest endpoints. If the ball crosses the midpoint of $G$, then $g\le3d$, so the two endpoint masses at radius $d$ are comparable by doubling. In either case \eqref{eq:density} gives $H_G(y)\asymp H_G(x)$ throughout $B_X(x,2r)$. Integration gives the doubling inequality.

If $r>d/4$, the inclusion $B_X(x,2r)\subset B_X(z,6r)$ and the already established estimate at $z$ give $\nu(B_X(x,2r))\lesssim F_z(r)$. It remains to bound the smaller ball from below. When $d\le r/2$, it contains $B_E(z,r/2)$. When $r/2<d<4r$, take the segment of length $r/4$ from $x$ toward $z$. It lies in $B_X(x,r)$ and in the half-gap adjoining $z$. The distance to $z$ on this segment ranges between $r/4$ and $4r$, so its density is bounded below by a fixed multiple of $F_z(r)/r$. Thus $\nu(B_X(x,r))\gtrsim F_z(r)$ in both cases.
\end{proof}

\subsection{Checking the criterion on basic intervals}

For the Cantor constructions below, the geometry often supplies \eqref{eq:decay}. The following lemma gives the form we need.

\begin{lemma}\label{lem:balls}
Suppose that for some $\tau\in(0,1/8)$, every $x\in E$ and $0<R\le1$ admit $y\in E$ with $4\tau R\le |y-x|\le R/2$. Then each $\mu\in\cD(E)$ satisfies \eqref{eq:decay}. For a homogeneous Cantor construction with $\theta=\inf_n c_n>0$, this hypothesis holds, and each basic interval $Q$ of length $L$ contains $B_E(u,\theta L/2)$ for some $u\in E$.
\end{lemma}
\begin{proof}
The annulus condition gives uniform perfectness, so the relative power estimate \cite[Section~2, (2)]{ORS} yields \eqref{eq:decay}, with $R=1$ following by doubling. When $\theta>0$, the first basic interval containing $x$ of length at most $R/2$ has length greater than $\theta R/2$. Its farther endpoint qualifies as $y$ with $\tau=\theta/16$. For the last assertion take $u$ to be the right endpoint of the first child of $Q$. Both ends of $Q$ are at least $\theta L$ from $u$.
\end{proof}

\begin{corollary}\label{cor:cylinder}
Suppose $\theta=\inf_n c_n>0$ and $\mu\in\cD(E)$. A doubling extension satisfying \eqref{eq:trace} exists if and only if
\begin{equation}\label{eq:packing}
 K_\mu=\sup_{Q\in\bigcup_{j\ge0}\cI_j}
 \frac{1}{\mu(Q)}\sum_{\substack{G\in\cG\\G\subset Q}}w_\mu(G)<\infty .
\end{equation}
For the extension defined by \eqref{eq:density},
\begin{equation}\label{eq:cylbound}
 \nu(Q)\lesssim(1+K_\mu)\mu(Q)\qquad(Q\text{ a basic interval}).
\end{equation}
\end{corollary}
\begin{proof}
First assume \eqref{eq:ballpacking}. In a basic interval $Q$ take the point $u$ from Lemma~\ref{lem:balls}. Since $Q\subset B_X(u,|Q|)$ and $Q$ contains the smaller intrinsic ball of radius $\theta|Q|/2$ at $u$, doubling gives $F_u(|Q|)\lesssim\mu(Q)$. Applying \eqref{eq:ballpacking} at $u$ proves \eqref{eq:packing}.

Conversely, assume $K_\mu<\infty$. For $x\in E$ and $0<r<1$, choose the first $j$ with $\ell_j\le r$ and write $B=B_X(x,r)$. Every level-$j$ interval meeting $B$ lies in $B_X(x,2r)$. Applying \eqref{eq:packing} to these disjoint intervals bounds the total weight of their later gaps by $K_\mu F_x(2r)$. Among the gaps formed through level $j$, consecutive ones are separated by an entire level-$j$ interval. Hence at most $2+2r/\ell_j$ meet $B$ in positive length. This number is bounded because $\ell_j>\theta r$. Each gap contained in $B$ has weight at most $2F_x(3r)$. Combining the two bounds gives \eqref{eq:ballpacking}. For $r=1$ use $Q=X$. Lemma~\ref{lem:balls} supplies \eqref{eq:decay}, and Theorem~\ref{thm:pack} yields the extension. Summing $\sigma_G(G)\lesssim w_\mu(G)$ over the gaps in $Q$ proves \eqref{eq:cylbound}.
\end{proof}

The global necessary condition of Lemma~\ref{lem:necessary} tests arbitrary extensions. It is also sufficient when the relative mass required in each parent is controlled by its average at that level.

\begin{corollary}\label{cor:uniform}
Suppose $\inf_n c_n>0$, $\mu\in\cD(E)$ and $\mu(E)=1$. For $I\in\cI_{n-1}$ let $A_n(I)$ be the total weight of the gaps formed in $I$ at level $n$, divided by $\mu(I)$. Denote its $\mu$-weighted average over the parents by $a_n$, so that
\[
 A_n(I)=\frac{1}{\mu(I)}\sum_{G\in\cG_n(I)}w_\mu(G),\qquad
 a_n=\sum_{I\in\cI_{n-1}}\mu(I)A_n(I).
\]
If $\sup_{I\in\cI_{n-1}}A_n(I)\le C a_n$ for all $n$ with the same $C$, then $\mu$ has a doubling extension if and only if $\sum_n a_n<\infty$. When this series converges, there is an extension satisfying \eqref{eq:trace}.
\end{corollary}
\begin{proof}
The series counts each gap weight once, so Lemma~\ref{lem:necessary} gives necessity. For $Q\in\cI_j$ and $n>j$, the level-$(n-1)$ descendants partition $E\cap Q$. By the assumed bound on $A_n(I)$, the total weight of the level-$n$ gaps in $Q$ is at most $C a_n\mu(Q)$. Summing over $n>j$ and applying Corollary~\ref{cor:cylinder} gives the extension.
\end{proof}

\section{Proof of the individual extension criterion}\label{sec:markov}

Throughout this section $2\le m_n\le M<\infty$. Let $C_j^-$ and $C_j^+$ be the level-$j$ cylinders containing $0$ and $1$, respectively, and let $C_0^-=C_0^+=X$. The mass ratios along these two extreme paths and their products over the depth in \eqref{eq:depth} are
\begin{equation}\label{eq:referencepaths}
 d_j^s=\frac{\mu(C_j^s)}{\mu(C_{j-1}^s)}
      =q_j(e_j^s\mid e_1^s,\ldots,e_{j-1}^s),\qquad
 U_n^s=\prod_{j=n+1}^{n+k_n-1}d_j^s
      =\frac{\mu(C_{n+k_n-1}^s)}{\mu(C_n^s)} .
\end{equation}

Fix a gap $G$ in a parent $I\in\cI_{n-1}$. At the left endpoint of $G$, choose the adjacent child of $I$ and thereafter always choose the rightmost child ($s=+$). At the right endpoint, start with the adjacent child on the right and continue along leftmost children ($s=-$). Denote by $J^s$ the cylinder reached after $k_n$ choices, counting the initial child. Its length is $\ell_{n-1+k_n}$.

The initial child is determined by the position of $G$ in its parent. Each later choice adds one more symbol shared with the extreme reference path. Summability of the logarithmic variations therefore bounds the total effect of the earlier history on the mass of $J^s$.

\begin{lemma}\label{lem:path}
Suppose \eqref{eq:positive} holds and $V<\infty$. Then
\begin{equation}\label{eq:path}
 \eps e^{-V}U_n^s\mu(I)\le\mu(J^s)\le e^V U_n^s\mu(I).
\end{equation}
In particular, if $G_*$ is a largest gap of $I$, then
\begin{equation}\label{eq:lowercost}
 w_\mu(G_*)\ge\eps e^{-V}(U_n^-+U_n^+)\mu(I).
\end{equation}
If $\theta=\inf_n c_n>0$ and $\mu\in\cD(E)$, then every gap $G$ of $I$ satisfies
\begin{equation}\label{eq:uppercost}
 w_\mu(G)\lesssim (U_n^-+U_n^+)\mu(I).
\end{equation}
\end{lemma}

\begin{proof}
The conditional probability of the initial child lies in $[\eps,1]$. At step $j=n+1+t$, the actual history and the reference history $(e_1^s,\ldots,e_{j-1}^s)$ end in the same $t$ symbols. Hence the logarithm of the conditional probability of choosing $e_j^s$ differs from $\log d_j^s$ by at most $v_t$. Across all steps after the first, the sum of these absolute differences is at most $V$. Exponentiation gives \eqref{eq:path}. When $k_n=1$, only the initial probability occurs.

A largest gap has length $|G_*|\ge R_n/(M-1)$, whereas \eqref{eq:depth} gives $|J^s|\le R_n/[2(M-1)]$. For either endpoint $z$ of $G_*$, the corresponding cylinder is contained in $B_X(z,|G_*|)$. Applying the lower bound in \eqref{eq:path} at both endpoints and adding proves \eqref{eq:lowercost}.

For the upper bound, let $L=|J^s|$ and fix the corresponding endpoint $z$ of $G$. The cylinder one step before $J^s$ has length greater than $R_n/[2(M-1)]$, so $L>\theta R_n/[2(M-1)]$. Lemma~\ref{lem:balls} supplies $u\in E\cap J^s$ such that
\[
 B_E(u,\theta L/2)\subset J^s,\qquad B_E(z,|G|)\subset B_E(u,L+R_n).
\]
The second inclusion follows from $|z-u|\le L$ and $|G|\le R_n$. The ratio $(L+R_n)/(\theta L/2)$ is bounded in terms of $M$ and $\theta$. Doubling at $u$ and the upper bound in \eqref{eq:path} now give
$F_z(|G|)\lesssim\mu(J^s)\le e^V U_n^s\mu(I)$.
Summing the estimates for the two endpoints gives \eqref{eq:uppercost}.
\end{proof}

The following comparison explains why the single endpoint in Theorem~\ref{thm:variation} suffices.
\begin{lemma}\label{lem:one-endpoint}
Under the hypotheses of Theorem~\ref{thm:variation},
\begin{equation}\label{eq:one-comparison}
 a_n:=\frac{F(R_n)}{F(\ell_{n-1})}\asymp U_n^-\asymp U_n^+
 \qquad(n\ge1).
\end{equation}
\end{lemma}
\begin{proof}
Put $t=R_n/[2(M-1)]$, $L=\ell_{n-1+k_n}$ and $L'=\ell_{n-2+k_n}$. The stopping rule gives $L\le t<L'$. At $0$ the corresponding child and parent intervals have masses $F(L)$ and $F(L')$, with $F(L)\ge\eps F(L')$. It follows that $F(t)\asymp F(L)$. Since $R_n=2(M-1)t$, doubling at $0$ gives $F(R_n)\asymp F(t)$. The telescoping identity \eqref{eq:referencepaths} gives
\[
 \frac{F(L)}{F(\ell_{n-1})}=d_n^- U_n^- .
\]
As $\eps\le d_n^-\le1$, this proves $a_n\asymp U_n^-$.

If $k_n=1$, both products equal one. For $k_n\ge2$, choose a largest gap $(a,b)$ in a level-$(n-1)$ parent $I$ and put $g=b-a$. Then $2t\le g\le 2(M-1)t$. At either endpoint $z$, let $J^s$ be the stopping cylinder and $Q^s$ its parent. The intervals $J^s$ and $Q^s$ share the endpoint $z$ and extend away from the gap. Since $|J^s|=L\le t<L'=|Q^s|$ and $t<g$,
\[
 E\cap J^s\subseteq B_E(z,t)\subseteq E\cap Q^s .
\]
The lower bound on child-to-parent ratios gives $\mu(B_E(z,t))\asymp\mu(J^s)$. The balls at $a$ and $b$ have equal radii and their centers are at distance at most $2(M-1)t$, so their masses are comparable by doubling. Applying \eqref{eq:path} at the two endpoints and cancelling $\mu(I)$ gives $U_n^-\asymp U_n^+$.
\end{proof}

\begin{proof}[Proof of Theorem~\ref{thm:variation}]
Set $H_n=U_n^-+U_n^+$. If $\nu$ extends $\mu$, choose one largest gap in each parent at every level. These gaps are disjoint, and the masses of the parents at any one level sum to $\mu(E)$. By \eqref{eq:lowercost} and Lemma~\ref{lem:necessary}, for a doubling extension $\nu$ we obtain
\[
 \eps e^{-V}\mu(E)\sum_{n\ge1}H_n\le\sum_{G\in\cG}w_\mu(G)
 \le 2D_\nu^3\nu(X).
\]
By \eqref{eq:one-comparison}, this proves necessity.

Conversely, suppose \eqref{eq:series} holds. Then $a_n\to0$ and $\sum_n H_n<\infty$. For every fixed $\delta>0$, the levels at which $\alpha_n\ge\delta$ have $a_n\gtrsim_\delta 1$ by doubling at $0$. There are only finitely many such levels, so $\alpha_n\to0$. Since $m_n\le M$, the contraction ratios $c_n=(1-\alpha_n)/m_n$ are bounded away from zero. For $Q\in\cI_j$ and $n>j$, the level-$(n-1)$ descendants of $Q$ have total $\mu$-mass $\mu(Q)$ and each has at most $M-1$ gaps at step $n$. By \eqref{eq:uppercost},
\[
 \sum_{\substack{G\in\cG\\G\subset Q}} w_\mu(G)
 \lesssim (M-1)\mu(Q)\sum_{n>j}H_n .
\]
This bounds the local packing constant in \eqref{eq:packing}. Corollary~\ref{cor:cylinder} provides an extension satisfying \eqref{eq:trace}. For later computations we record the equivalent product criterion
\begin{equation}\label{eq:producttest}
 \mu\in\cR(E)\quad\Longleftrightarrow\quad
 \sum_{n\ge1}(U_n^-+U_n^+)<\infty .
\end{equation}
\end{proof}

\begin{proof}[Proof of Corollary~\ref{cor:finite}]
For a law of memory $h$, $v_l=0$ whenever $l\ge h$, and the remaining variations are finite by \eqref{eq:positive}. For $j>h$ the full extreme history gives the same transition probability as its last $h$ symbols, so $d_j^s=b_j^s$. The product $P_n^s$ is obtained from $U_n^s$ by omitting at most $h$ initial factors. Each lies in $[\eps,1]$, whence
\[
 \eps^h P_n^s\le U_n^s\le P_n^s .
\]
The product series in \eqref{eq:producttest} therefore converges precisely when $\sum_{n\ge1}T_n<\infty$, proving the claim.
\end{proof}

\begin{proposition}[A balance condition for intrinsic doubling]\label{prop:balanced}
Suppose $2\le m_n\le M<\infty$, \eqref{eq:positive} holds, and $V<\infty$. If a constant $C_0\ge1$ satisfies
\begin{equation}\label{eq:balance}
 C_0^{-1}\le\prod_{j=u}^v\frac{d_j^+}{d_j^-}\le C_0\qquad(2\le u\le v),
\end{equation}
then $\mu\in\cD(E)$, with a doubling constant depending only on $M,\eps,V,C_0$. In particular, this holds if $d_j^+=d_j^-$ for all $j\ge2$.
\end{proposition}

\begin{proof}
Consider two consecutive level-$n$ cylinders in left-to-right order. Let $i$ be the first level at which their words differ. The common prefix cancels from the ratio of their masses, and the ratio of the two transition probabilities at level $i$ lies in $[\eps,\eps^{-1}]$. From then on, the left word uses only rightmost children and the right word only leftmost children. As in the proof of \eqref{eq:path}, the conditional probability of each suffix is within a factor $e^V$ of the corresponding product $\prod_{j=i+1}^n d_j^s$. By \eqref{eq:balance}, the two cylinder masses are uniformly comparable.

Given $x\in E$ and $0<r<1$, let $n$ be the least index with $\ell_n\le r$. The level-$n$ cylinder containing $x$ lies in $B_X(x,r)$. Since $\ell_{n-1}>r$, the interval $B_X(x,2r)$ meets at most six level-$(n-1)$ cylinders. Their children form a block of at most $6M$ consecutive level-$n$ cylinders, including the one containing $x$. Comparing masses along this block gives $\mu(B_E(x,2r))\lesssim\mu(B_E(x,r))$. For $r\ge1$, both intrinsic balls equal $E$.
\end{proof}

\section{Universal extension, restriction and gap placement}\label{sec:global}

\subsection{Fatness and the deletion ratios}

For equal gaps the equivalence of \ref{item:fat} and \ref{item:powers} follows from Han, Wang and Wen~\cite{HWW} for arbitrary branching. In our notation each of the $m_n-1$ gaps has relative length $\alpha_n/(m_n-1)$, so their total relative length is $\alpha_n$.

Now suppose $m_n\le M$ and allow unequal gaps. The implication from \ref{item:powers} to \ref{item:fat} will follow from the stronger restriction assertion proved in Section~\ref{sub:restriction}. Here we prove that fatness forces the power sums to converge.

To do so, refine the construction to satisfy the central-gap hypothesis of Cs\"ornyei and Suomala~\cite[Theorem~1.3]{CS}. In the hull $H$ of a block of at least two consecutive children of an original parent, split at a longest intervening gap. Continue with the two blocks separately; at a single original child continue with its own children. This binary refinement has limit $E$, since at most $M-1$ splits along any branch complete one original stage. If the common child length is at least $|H|/(2M)$, the gap is separated from each end of $H$ by at least $|H|/(2M)$. Otherwise the children occupy at most half of $H$ and its longest gap has length at least $|H|/(2(M-1))$. In both cases the gap meets the concentric subinterval of length $(1-1/(2M))|H|$. The cited theorem now gives, for each $s>0$, a real-line doubling measure $\lambda$ with $\lambda(G)/\lambda(H)\asymp(|G|/|H|)^s$ at all splits. The first split of each original parent $I$ removes a gap of length at least $\alpha_n|I|/(M-1)$. Thus, if $\sum_n\alpha_n^s=\infty$, the retained $\lambda$-mass is at most $\lambda(X)\prod_n(1-b\alpha_n^s)=0$ for a fixed $0<b<1$. This proves that \ref{item:fat} implies \ref{item:powers} in the bounded-branching case.

\subsection{Sufficiency in the two geometric cases}\label{sub:univsuff}

We use the same geometric observation twice, first for length and then for an arbitrary ambient doubling measure. When a ball is much longer than a child interval, it can contain a whole block of consecutive children.

\begin{lemma}[From basic intervals to balls]\label{lem:blocks}
Suppose that each level-$n$ gap has length at most $A\ell_n$ with $A$ independent of $n$. Let $\nu\in\cD(X)$ and suppose $\nu(E\cap Q)\ge\eta\,\nu(Q)$ for every basic interval $Q$, including $X$, with $\eta>0$. Then
\begin{equation}\label{eq:blockballs}
 \nu(B_X(x,2r))\le C\,\eta^{-1}\nu(B_E(x,r))
 \qquad(x\in E,\ r>0),
\end{equation}
where $C$ depends only on $A$ and the doubling constant of $\nu$.
\end{lemma}
\begin{proof}
For $0<r<1$ choose $n$ with $\ell_n\le r<\ell_{n-1}$. Let $I$ be the level-$(n-1)$ interval containing $x$ and put $h=(1+A)\ell_n$. If $r\le4h$, the child $Q$ containing $x$ lies in $B_X(x,r)$ and has length at least $r/[4(1+A)]$. Doubling about its midpoint gives $\nu(B_X(x,2r))\lesssim\nu(Q)\le\eta^{-1}\nu(E\cap Q)$.

Suppose $r>4h$. Group each child of $I$ with the gap on its right, taking the last child alone. Each resulting piece has length at most $h$, and its mass is at most a constant times that of its child, by doubling about the child's midpoint. The interval $I\cap B_X(x,r)$ has length at least $r$. Discard the pieces cut by its two ends. The complete pieces that remain form an interval $J$ of length at least $r-2h\ge r/2$. Its midpoint is within $r$ of $x$, so $\nu(B_X(x,2r))\lesssim\nu(J)$. Summing over the children $Q$ of these pieces now gives
\[
 \nu(J)\lesssim\sum_Q\nu(Q)
 \le\eta^{-1}\sum_Q\nu(E\cap Q)\le\eta^{-1}\nu(B_E(x,r)).
\]
For $r\ge1$, use the hypothesis with $Q=X$.
\end{proof}

\begin{proof}[Sufficiency in Theorem~\ref{thm:universal}]
Assume $\sum_n\alpha_n^s<\infty$ for every $s>0$. In particular, $\alpha_n\to0$ and $P=|E|=\prod_n(1-\alpha_n)>0$. Both geometric assumptions in the theorem give a constant $A\ge1$ such that
\begin{equation}\label{eq:equal-lengths}
 |G|\le A\alpha_n\ell_n\qquad(I\in\cI_{n-1},\quad G\in\cG_n(I)).
\end{equation}
Indeed, when $m_n\le M$ we have $\theta=\inf_n(1-\alpha_n)/m_n>0$. Each gap has length at most $\alpha_n\ell_{n-1}\le\theta^{-1}\alpha_n\ell_n$. When the gaps are equal, their common length is $\alpha_n\ell_{n-1}/(m_n-1)$, and its ratio to $\ell_n$ is $\frac{m_n}{m_n-1}\frac{\alpha_n}{1-\alpha_n}\le 2\alpha_n/\inf_j(1-\alpha_j)$.

For each $Q\in\cI_n$, the remaining length satisfies $|E\cap Q|=\ell_n\prod_{j>n}(1-\alpha_j)\ge P|Q|$. Lebesgue measure on $X$ therefore satisfies Lemma~\ref{lem:blocks} with $\eta=P$, since \eqref{eq:equal-lengths} gives $|G|\le A\ell_n$. As $|B_X(x,2r)|\ge r$ for $0<r\le1$, we obtain $|B_E(x,r)|\ge cr$ uniformly over $x\in E$ and $0<r\le1$.

Fix $\mu\in\cD(E)$. Take $\tau\in(0,1/8)$ small enough that $8\tau<c/2$. Since $|B_E(x,R/2)|\ge cR/2$, this ball contains a point at distance greater than $4\tau R$ from $x$. Lemma~\ref{lem:balls} gives \eqref{eq:decay} with some exponent $\gamma>0$. For a level-$n$ gap $G$ with endpoint $z$, let $Q$ be the child adjoining $z$ on that side. The estimate $|E\cap Q|\ge P\ell_n$ gives a point of $E\cap Q$ at distance at least $P\ell_n/4$ from both ends of $Q$. Doubling at this point yields $F_z(\ell_n)\lesssim\mu(Q)$. If $|G|\le\ell_n$, apply \eqref{eq:decay} and \eqref{eq:equal-lengths}. If $|G|>\ell_n$, then $\alpha_n\ge1/A$ and $|G|\le A\ell_n$, so doubling gives the same conclusion. Since the two endpoint terms are comparable, for either adjacent child we obtain
\begin{equation}\label{eq:equal-charge}
 w_\mu(G)\lesssim \alpha_n^\gamma\mu(Q).
\end{equation}

We verify \eqref{eq:ballpacking} for $B=B_X(x,r)$, $x\in E$, $0<r\le1$. At each level with $\ell_n\le r$, a gap contained in $B$ has an adjacent child contained in $B_X(x,2r)$. A child adjoins at most two gaps of its level. Summing \eqref{eq:equal-charge} at these levels bounds their total contribution by $C F_x(2r)\sum_n\alpha_n^\gamma$. If any positive level satisfies $\ell_n>r$, take the last such level $N$. Consecutive gaps formed through level $N$ are separated by a complete basic interval of length $\ell_N>r$. Hence at most two of them lie in $B$, and each has weight at most $2F_x(3r)$. Intrinsic doubling gives \eqref{eq:ballpacking}. Theorem~\ref{thm:pack} supplies the required extension with \eqref{eq:trace}.
\end{proof}

\subsection{An intrinsic measure when a power sum diverges}

\begin{proof}[Necessity of the power-sum condition in Theorem~\ref{thm:universal}]
Suppose that a power sum diverges. Since $0<\alpha_n<1$, we can choose $0<s<1$ such that $\sum_n\alpha_n^s=\infty$. We construct a single intrinsically doubling probability measure $\mu$ whose required gap masses have infinite sum.

Put $a_s=2^s-1$ and define two probability densities on $(0,1)$ by
\[
 w_L(u)=
 \begin{cases}
 s u^{s-1},&0<u\le 1/2,\\
 s a_s(1-u)^{s-1},&1/2<u<1,
 \end{cases}
 \qquad w_R(u)=w_L(1-u).
\]
For a parent with $m$ children, integrate the chosen density over the $m$ equal subintervals of $(0,1)$ to obtain the transition probabilities, in order from left to right. Use $w_L$ after a leftmost symbol and $w_R$ after a rightmost symbol. At the root and after an interior symbol choose $w_L$. The resulting measure has positive mass on every basic interval. In either row the probability of either extreme child is at least $a_s m^{-s}$. When the same extreme is repeated, its probability is exactly $m^{-s}$. Moreover, the combined probability of the $b$ children nearest either end is at least $a_s 2^{-s}(b/m)^s$ for $1\le b\le m$. This follows by integration up to $b/m$ when $b/m\le 1/2$, and by retaining the half-interval when $b/m>1/2$.

We verify intrinsic doubling in the two geometries of the theorem. If $m_n\le M$, the two densities are bounded below by a positive constant depending only on $s$, so all the transition probabilities are bounded below uniformly in $n$. The left and right persistence probabilities both equal $m_n^{-s}$. Proposition~\ref{prop:balanced} with memory one therefore applies for every allowed placement of the gaps.

For equal gaps and arbitrary $m_n$, we apply Wei, Wen and Wen~\cite[Theorem~2]{WWW15}. Each row and each concatenation of two rows of the same length has uniformly comparable sums over adjacent blocks of equal size. Indeed, on one or two consecutive unit intervals the densities defining these rows are comparable to the periodic weight $\operatorname{dist}(u,\mathbb Z)^{s-1}$. For an interval $J$ of length at most $1/4$, integration gives mass comparable to $|J|(\operatorname{dist}(J,\mathbb Z)+|J|)^{s-1}$, and for $|J|\ge1/4$ the mass is comparable to $|J|$. Thus adjacent blocks have comparable masses with a constant depending only on $s$. This verifies the row condition and the concatenation conditions at all block sizes, including the terminal block size in part~(b) of their theorem. For the product condition in part~(a), follow the rightmost descendants of a child and the leftmost descendants of its right neighbor for the same number of steps. The first factors have ratio between $a_s$ and $a_s^{-1}$, and at every subsequent level $j$ both factors equal $m_j^{-s}$. The product condition follows, and hence $\mu\in\cD(E)$ in this case as well.

We claim that for any basic interval $Q$, either endpoint $z$ of $Q$, and $0<r\le |Q|$,
\begin{equation}\label{eq:witness-end}
 \mu\bigl(Q\cap B_E(z,r)\bigr)\ \gtrsim\ (r/|Q|)^s\mu(Q).
\end{equation}
It suffices to consider $r<|Q|$. Starting from $Q$, follow the descendants touching $z$ until the first one of length at most $r$. Denote its parent by $H$, its length by $\ell$, and the number of children of $H$ by $m$. Thus $\ell\le r<|H|$. If $Q$ and $H$ have levels $j$ and $k$, respectively, then
\[
 \mu(H)\ge a_s\Bigl(\prod_{i=j+1}^k m_i^{-1}\Bigr)^s\mu(Q)
       \ge a_s(|H|/|Q|)^s\mu(Q),
\]
since only the first choice on this path can lose the factor $a_s$, and $c_i\le m_i^{-1}$. For $H=Q$ the product is empty.
Under bounded branching the endpoint child of $H$ is contained in the ball and has mass at least $a_s M^{-s}\mu(H)$. This proves \eqref{eq:witness-end} because $r<|H|$. In the equal-gap case the spacing of consecutive child beginnings is $h=\ell+g=(|H|-\ell)/(m-1)\le2|H|/m$, where $g$ is the common gap length in $H$. The $b$ children nearest $z$ span length $(b-1)h+\ell$. Take the largest $b$ for which this length is at most $r$. Then $1\le b<m$ and $r<bh+\ell\le 2bh$, so $b/m\ge r/(4|H|)$. Their combined mass is at least $a_s2^{-s}(b/m)^s\mu(H)$. This gives \eqref{eq:witness-end} also for unbounded branching.

Fix $I\in\cI_{n-1}$. Under bounded branching choose a largest gap $G$ in $I$ and an adjacent child $Q$. We have $|G|\ge\alpha_n|I|/(M-1)$ and $\mu(Q)\gtrsim\mu(I)$ by uniform positivity. Applying \eqref{eq:witness-end} at their common endpoint with $r=\min\{|G|,|Q|\}$ gives $w_\mu(G)\gtrsim\alpha_n^s\mu(I)$. For equal gaps, assign to each child $Q$ an adjacent level-$n$ gap $G$ in $I$. Here $|G|/|Q|=m_n\alpha_n/((m_n-1)(1-\alpha_n))\ge\alpha_n$, so the assigned endpoint contributes at least $c\alpha_n^s\mu(Q)$ by the same estimate. Each endpoint term is assigned at most once. Thus in both cases, using $\mu(E)=1$,
\[
 \sum_{G\in\cG}w_\mu(G)
 =\sum_{n\ge1}\sum_{I\in\cI_{n-1}}\sum_{G\in\cG_n(I)}w_\mu(G)
 \ \gtrsim\ \sum_{n\ge1}\alpha_n^s\sum_{I\in\cI_{n-1}}\mu(I)
 =\infty .
\]
Lemma~\ref{lem:necessary} precludes a doubling extension of $\mu$.
\end{proof}

\subsection{Restriction of ambient doubling measures}\label{sub:restriction}

\begin{proof}[Completion of the proof of Theorem~\ref{thm:universal}]
We prove $\ref{item:powers}\Rightarrow\ref{item:restrict}\Rightarrow\ref{item:fat}$ under either geometric hypothesis of the theorem. Fix $\nu\in\cD(X)$. To apply Lemma~\ref{lem:blocks}, we estimate how much of each basic interval survives later deletions. We use the tail estimate from the proof of the thickness criterion of Ojala, Rajala and Suomala~\cite[Theorem~3.2]{ORS} inside each basic interval.

Let $b_n$ bound the fraction of mass lost in any one parent at stage $n$, so that $\sum_{G\in\cG_n(I)}\nu(G)\le b_n\nu(I)$ for $I\in\cI_{n-1}$. If $Q\in\cI_k$, its descendants at any one level are disjoint and have total mass at most $\nu(Q)$. Summation over the levels gives
\[
 \nu(Q\setminus E)\le \nu(Q)\sum_{n>k} b_n .
\]
If $\sum_n b_n<\infty$, then every sufficiently deep $Q$ retains at least half its mass. Each of the finitely many earlier basic intervals contains a descendant at that depth of positive $\nu$-mass. Taking the minimum of the resulting finitely many ratios yields
\begin{equation}\label{eq:retained}
 \nu(E\cap Q)\ge c_\nu\,\nu(Q)\qquad\text{for every basic interval }Q
\end{equation}
with $c_\nu>0$. The summability of the loss bounds suffices for this estimate for any branching sequence.

Assume \ref{item:powers}. In each parent $I$ assign every gap $G$ to the child $Q$ immediately to its left, and let $H$ be the closed interval spanned by $G$ and $Q$. By \eqref{eq:equal-lengths}, $|G|\le A\alpha_n\ell_n$ and $|H|\le(1+A)\ell_n$. Thus $\nu(H)\lesssim\nu(Q)$ by doubling about the midpoint of $Q$. Applying the nested-interval estimate \eqref{eq:ambientpower} to $\overline G\subset H$ gives, for some $q_\nu>0$,
\[
 \nu(G)\le C_\nu (|G|/|H|)^{q_\nu}\nu(H)
        \lesssim\alpha_n^{q_\nu}\nu(Q).
\]
Each child is used at most once. Summing over gaps in $I$ gives the loss bound $b_n=C\alpha_n^{q_\nu}$, whose series converges by \ref{item:powers}. Hence \eqref{eq:retained} holds uniformly in $Q$. Lemma~\ref{lem:blocks}, now applied to $\nu$ with $\eta=c_\nu$, gives
\[
 \nu(B_X(x,2r))\lesssim\nu(B_E(x,r))
 \qquad(x\in E,\ r>0).
\]
Consequently $\nu|_E$ has full support and is doubling, proving \ref{item:restrict}. The same estimate gives \eqref{eq:trace} with $\mu=\nu|_E$.

Finally, let $\lambda$ be a locally finite full-support doubling measure on $\mathbb R$. Its restriction to $X$ belongs to $\cD(X)$. Indeed, for $x\in X$ and $0<r\le1$, the interval $B_X(x,r)$ has length at least $r$ and its midpoint lies within $r$ of $x$. Compare the balls of radii $r/2$ and $3r$ about that midpoint. Under \ref{item:restrict}, it follows that $\lambda|_E\in\cD(E)$, so $\lambda(E)>0$. This proves \ref{item:fat}.
\end{proof}

\subsection{A fat set with unequal gaps}\label{sec:unbounded}

We place a large gap beside the leftmost child at each stage. The mass of the intervals meeting $0$ will then decay too slowly for any intrinsic doubling measure to extend.

\begin{proof}[Proof of Example~\ref{thm:unbounded}]
Suppose first that $\mu$ is a full-support measure on $E$ with a doubling extension $\nu$ to $X$. Taking the exponent $q>0$ of $\nu$ in \eqref{eq:ambientpower} gives
\begin{equation}\label{eq:localobstruction}
 \liminf_{r\downarrow0}\frac{\log\mu(B_E(x,r))}{\log r}\ge q
 \qquad(x\in E),
\end{equation}
by taking $I=X$ and $J=B_X(x,r)$ in \eqref{eq:ambientpower}.

Set $m_n=2^{n^2+1}$ and $c_n=(1-2^{-n})/m_n$. In each parent, in units of its length, let the gap between the first and second children have width $g_n$, and give each of the other $m_n-2$ gaps width $b_n$, where
\[
 b_n=2^{-(n+1)^3},\qquad g_n=2^{-n}-(m_n-2)b_n\ge 2^{-(n+1)} .
\]
The inequality follows from $(n+1)^3\ge n^2+n+2$. The prescribed intervals and gaps fill exactly one parent, and the two outer endpoints are retained. In particular $\sum_n\alpha_n^s<\infty$ for every $s>0$.

Fix $\nu\in\cD(X)$ and use its constants in \eqref{eq:ambientpower}. In each level-$(n-1)$ interval $I$, the gaps created at the next step have total $\nu$-mass at most $\eta_n\nu(I)$, where
\[
 \eta_n=C\left(2^{-nq}+2^{n^2+1-q(n+1)^3}\right),\qquad
 \sum_{n=1}^\infty\eta_n<\infty .
\]
Since $\sum_n\eta_n<\infty$, the estimate \eqref{eq:retained} with $Q=X$ and $b_n=\eta_n$ gives $\nu(E)>0$. This applies in particular to the restriction to $X$ of every full-support doubling measure on the line. Thus $E$ is fat.

Now take any $\mu\in\cD(E)$ and normalize $\mu(E)=1$. Put $I_n=[0,\ell_n]$ and $r_n=2^{-(n+1)}\ell_{n-1}$. The first child of $I_{n-1}$ has length at most $r_n$ and the second begins strictly beyond $r_n$. Hence $B_E(0,r_n)=E\cap I_n$. Iterating the intrinsic doubling inequality from $r_n$ to $\ell_{n-1}$ gives
\begin{equation}\label{eq:slow}
 \mu(I_n)\ge D_\mu^{-(n+1)}\mu(I_{n-1})
 \ge D_\mu^{-n(n+3)/2}.
\end{equation}
On the other hand,
\[
 -\log\ell_n\ \ge\ (\log2)\sum_{j=1}^n(j^2+1).
\]
It follows that $-\log\mu(I_n)=O(n^2)$, whereas $-\log\ell_n$ grows at least as fast as a positive multiple of $n^3$. Since $E\cap I_n=B_E(0,\ell_n)$, the lower local dimension of $\mu$ at $0$ is zero. This contradicts \eqref{eq:localobstruction} for every prospective doubling extension, so $\cD(E)\cap\cR(E)=\varnothing$. The class $\cD(E)$ is nonempty by the existence theorem of Luukkainen and Saksman~\cite{LS}, since $E$ is a compact doubling metric space. The restriction of Lebesgue measure belongs to $\cR(E)$ and has positive mass by fatness.
\end{proof}

\section{Extension thresholds and endpoint dimensions}\label{sec:critical}

\subsection{A measure depending on the length of the current run}

\begin{example}[A threshold for unbounded memory]\label{ex:run}
Take $m_n=3$, $\alpha_n=(n+1)^{-2}$, and give both gaps in every parent the same length $R_n/2$. This uniform Cantor set has length
\[
 |E|=\prod_{n\ge1}\bigl(1-(n+1)^{-2}\bigr)=\tfrac12 .
\]
Although $|E|>0$, the set is not fat by \cite{HWW}, since $\sum_n\alpha_n^{1/2}=\infty$. Fix $0<\eta<1/4$. Initially and after the middle symbol $2$, choose each child with probability $1/3$. If the last symbol is $1$ or $3$, let $L$ be the length of the run of that same symbol at the end of the word. Repeat it with probability
\[
 p_L=\tfrac12+\eta(1-2^{-L}).
\]
Give each of the other children probability $(1-p_L)/2$, and denote the resulting measure by $\mu_\eta$. This law has unbounded memory and defines an intrinsic doubling measure. Its extension threshold is
\begin{equation}\label{eq:runthreshold}
 \mu_\eta\in\cR(E)
 \quad\Longleftrightarrow\quad
 \eta<1/\sqrt{3}-1/2 .
\end{equation}
\end{example}
\begin{proof}
For every $L\ge1$, the words $2\,1^L$ and $1^{L+1}$ have the same length and the same last $L$ symbols, but their terminal runs of $1$ have lengths $L$ and $L+1$, respectively. Their probabilities of repeating the last symbol differ, so the law has no fixed finite memory.

All transition probabilities are at least $1/8$. If two histories agree in their last $l\ge1$ symbols, their next rows coincide unless the common suffix consists entirely of one extreme symbol. In that case both run lengths are at least $l$, so the two repetition probabilities differ by at most $\eta 2^{-l}$. The same bound holds for each remaining entry. By uniform positivity, $v_l\le8\eta 2^{-l}$, and $v_0<\infty$. On the extreme reference paths one has $d_j^-=d_j^+=p_{j-1}$ for $j\ge2$. Proposition~\ref{prop:balanced} gives $\mu_\eta\in\cD(E)$, so Theorem~\ref{thm:variation} applies.

We compute the stopping depth for the more general parameters $m_n=m\ge3$ and $\alpha_n=(n+1)^{-a}$, $a>0$. Here $c_j=(1-\alpha_j)/m\le1/m$. With $M=m$, \eqref{eq:depth} gives $k_n\le\lceil\log_m(2(m-1)/\alpha_n)\rceil=O(\log n)$ as $n\to\infty$. Uniformly for $1\le k\le k_n$,
\[
 \frac{\ell_{n-1+k}}{\ell_{n-1}}
   =m^{-k}\prod_{j=n}^{n+k-1}(1-\alpha_j),\qquad
 \left|\sum_{j=n}^{n+k-1}\log(1-\alpha_j)\right|=O(n^{-a}\log n).
\]
The product of the factors $1-\alpha_j$ tends to one uniformly in $k$. Comparing the lengths at the stopping depth and at the preceding depth with $R_n/[2(m-1)]$ yields
\begin{equation}\label{eq:kasymp}
 k_n=\frac{a}{\log m}\log n+O(1).
\end{equation}

Returning to $m=3$ and $a=2$, put $p_\infty=1/2+\eta$. Since $|\log p_L-\log p_\infty|\le2\eta\,2^{-L}$, \eqref{eq:one-comparison} and the left endpoint product give
\[
 \frac{F(R_n)}{F(\ell_{n-1})}\asymp U_n^-=\prod_{j=n+1}^{n+k_n-1}p_{j-1}
 \asymp p_\infty^{k_n-1}\asymp n^{2\log p_\infty/\log 3}.
\]
The exponent is less than $-1$ precisely in the range \eqref{eq:runthreshold}. At $\eta=1/\sqrt3-1/2$ the terms are comparable to $1/n$ and no extension exists. In particular, $\mu_{1/20}\in\cD(E)\cap\cR(E)$ and $\mu_{1/10}\in\cD(E)\setminus\cR(E)$.

\end{proof}

\subsection{One-step laws and the critical case}

Keep $m_n=m\ge3$ and $\alpha_n=(n+1)^{-a}$, $a>0$, and allow any placement of the gaps. Start with the uniform distribution and use the uniform row after any interior symbol. After an extreme symbol at level $j-1$, repeat the same extreme with probability $p_j$ and divide $1-p_j$ equally among the other $m-1$ children. We take $(p_j)_{j\ge2}$ in a compact subinterval of $(0,1)$. Then \eqref{eq:positive} holds, and $d_j^-=d_j^+=p_j$ for $j\ge2$, so Proposition~\ref{prop:balanced} gives intrinsic doubling.

For $p_j=p$ constant, Corollary~\ref{cor:finite} and \eqref{eq:kasymp} give $T_n=2p^{\max(0,k_n-2)}\asymp n^{a\log p/\log m}$, so the measure extends exactly when $p<m^{-1/a}$. For $m=3$, $a=2$, the set still has length $1/2$ and the threshold is unchanged if the two gaps in each parent have lengths $R_n/(n+2)$ and $(n+1)R_n/(n+2)$ in either order. For $0<a\le1$ the retained-length product is zero, yet each $p\in(0,m^{-1/a})$ still gives an extendable measure.

\begin{corollary}\label{cor:critical}
Set $p_*=m^{-1/a}$ and let $\beta\in\mathbb R$. For all sufficiently large $j$ let
\begin{equation}\label{eq:perturb}
 p_j=p_*\exp\!\left(-\beta\frac{\log\log j}{\log j}\right).
\end{equation}
Choose any earlier values in $(0,1)$. The resulting measure $\mu_\beta$ has a doubling extension if and only if $\beta>(\log m)/a$. For every $\beta$ and every endpoint $z$ of a complementary gap,
\begin{equation}\label{eq:dimension}
 \lim_{r\downarrow0}\frac{\log\mu_\beta(B_E(z,r))}{\log r}=\frac1a .
\end{equation}
\end{corollary}
\begin{proof}
The sequence $p_j$ tends to $p_*$ and stays in a compact subinterval of $(0,1)$. Put $f(t)=\log\log t/\log t$. The derivative satisfies
$\abs{f'(t)}\lesssim (\log\log t)/(t(\log t)^2)$ for large $t$. Since $k_n=O(\log n)$, the mean value theorem gives
\[
 \sum_{j=n+2}^{n+k_n-1} f(j)=(k_n-2)f(n)+o(1)
 =\frac{a}{\log m}\log\log n+o(1).
\]
Also $(k_n-2)\log p_*=-\log n+O(1)$ by \eqref{eq:kasymp}. Thus
\[
 T_n\asymp \frac{1}{n(\log n)^{a\beta/\log m}} .
\]
The logarithmic series test and Corollary~\ref{cor:finite} give the assertion, including divergence at equality.

Fix a gap endpoint $z$ and its level-$N$ cylinder $Q_N$ for each $N$. After a fixed initial word, the address of $z$ uses a single extreme direction. Thus
$\log\mu_\beta(Q_N)=N\log p_*+o(N)$ by convergence of $\log p_j$. Similarly $\log\ell_N=-N\log m+o(N)$ since $\alpha_n\to0$. Here $\theta=\inf_n c_n>0$. Lemma~\ref{lem:balls} and doubling give $\mu_\beta(B_E(z,\ell_N))\asymp\mu_\beta(Q_N)$, since $E\cap Q_N$ lies in the ball and contains an intrinsic ball of radius $\theta\ell_N/2$. Monotonicity for $\ell_{N+1}\le r\le\ell_N$ gives \eqref{eq:dimension}.
\end{proof}

The two parameters $\beta=0$ and $\beta=2(\log m)/a$ give opposite extension behavior on the same set, even though \eqref{eq:dimension} agrees at every gap endpoint. The test detects how much mass is present over a block of $O(\log n)$ levels beginning at the $n$th deletion. The limit defining local dimension averages over the entire address and loses precisely this correction.


\end{document}